\documentclass[a4paper,11pt]{amsart}

\usepackage[T1]{fontenc}
\usepackage{lmodern} 
\usepackage[english]{babel} 
\usepackage{microtype}
\usepackage[margin=2.5cm]{geometry}

\usepackage{csquotes}
\usepackage[
backend=biber,
style=numeric-comp,
sorting=nyt,
maxbibnames=99
]{biblatex}
\usepackage{mathtools,amssymb,amsthm}
\usepackage{enumitem}
\newlist{compactitem}{itemize}{3}
\setlist[compactitem]{topsep=2pt,partopsep=0pt,itemsep=0pt,parsep=0pt}
\setlist[compactitem,1]{label=\textbullet}
\setlist[compactitem,2]{label=--}
\setlist[compactitem,3]{label=*}

\usepackage{xcolor}
\definecolor{darkred}{RGB}{160,0,0}
\definecolor{darkblue}{RGB}{0,0,160}
\definecolor{lightpurple}{RGB}{140,50,150}
\usepackage[colorlinks=true,linkcolor=darkblue,citecolor=lightpurple,
  urlcolor=darkblue]{hyperref}
\usepackage[sort,nameinlink]{cleveref}
\usepackage{thmtools}

\usepackage{extarrows}

\declaretheorem[style=definition,name=Theorem,numberwithin=section]{theorem}
\declaretheorem[style=definition,name=Lemma,sibling=theorem]{lemma}
\declaretheorem[style=definition,name=Proposition,sibling=theorem]{proposition}
\declaretheorem[style=definition,name=Corollary,sibling=theorem]{corollary}
\declaretheorem[style=definition,name=Definition,sibling=theorem]{definition}

\declaretheorem[style=definition,name=Remark,sibling=theorem]{remark}
\declaretheorem[style=definition,name=Conjecture,sibling=theorem]{conjecture}

\numberwithin{equation}{section}

\newcommand{\NN}{\mathbb{N}}

\newcommand{\CC}{\mathbb{C}}

\DeclareMathOperator{\supp}{supp}

\usepackage{tikz-cd}
\title[Cyclotomic numerical semigroups]{Cyclotomic numerical semigroups
	of embedding dimension four are complete intersections}
\author{Niclas Niederdrenk}
\date{November 25, 2026; revised December 4, 2026} 

\begin{document}

	\begin{abstract}
		We prove that every cyclotomic numerical semigroup of embedding
		dimension four is a complete intersection. Using the Markov basis
		from Bresinsky's presentation, we compute several coefficients of
		the formal logarithm of the Hilbert numerator and apply Bessel's
		inequality to the corresponding power sums.
	\end{abstract}

\maketitle

\section{Introduction}

Throughout this paper, we write $\NN=\{0,1,2,\ldots\}$ and let $K$
denote a field. We write $A\subset B$ to mean that $A$ is a subset
of $B$, allowing equality.

\begin{definition}
	A \emph{numerical semigroup} is a submonoid $M\subset\mathbb{N}$
	such that $\mathbb{N}\setminus M$ is finite.
	The elements of $\mathbb{N}\setminus M$ are called the \emph{gaps}
	of $M$. The \emph{Frobenius number} of $M$ is
	$F(M)=\max(\mathbb{Z}\setminus M)$, and its \emph{conductor}
	is $c(M)=F(M)+1$.
\end{definition}

\begin{definition}
	The \emph{Hilbert series} of $M$ is
	\[
	H_M(q) = \sum_{m\in M} q^m.
	\]
	The \emph{semigroup polynomial} of $M$ is
	\[
	P_M(q) = (1-q)H_M(q)
	= 1-(1-q)\sum_{g\in\mathbb{N}\setminus M} q^g.
	\]
\end{definition}

The semigroup polynomial $P_M(q)$ is monic of degree $c(M)$ and
satisfies $P_M(0)=P_M(1)=1$.

\begin{definition}
	A numerical semigroup $M$ is called \emph{cyclotomic} if
	$P_M(q)$ is a product of cyclotomic polynomials.
\end{definition}

\begin{definition}
	Let $\{n_1,\ldots,n_e\}$ be the unique minimal generating set of $M$.
	Then $e=e(M)$ is called the \emph{embedding dimension} of $M$.
\end{definition}

Let $K$ be a field and let $M=\langle n_1,\ldots,n_e\rangle$ be a
numerical semigroup with $e(M)=e$. Give $R=K[x_1,\ldots,x_e]$ the grading defined by
$\deg x_i=n_i$, and give $K[t]$ the standard grading $\deg t=1$.
Consider the graded $K$-algebra homomorphism
\[
\phi\colon R\longrightarrow K[t],
\qquad x_i\longmapsto t^{n_i}.
\]
Its kernel $I_M=\ker\phi$ is a binomial ideal, and its image is the
semigroup ring 
\[
	K[M]=K[t^{n_1},\ldots,t^{n_e}] \cong R/I_M.
\]

\begin{definition}
	A numerical semigroup $M$ of embedding dimension $e$ is called a
	\emph{complete intersection} if its defining ideal $I_M$ can be
	generated by $e-1$ binomials.
\end{definition}

Equivalently, $M$ is a complete intersection if and only if its
semigroup ring $K[M]$ is a complete intersection
\cite[Section~6]{Stanley2025}.

For the following conjecture, see \cite[Conjecture~1]{Ciolan2016},
\cite[Problem~27]{Moscariello2025}, and \cite[Conjecture~6.1]{Stanley2025}.

\begin{conjecture}\label{main-conjecture}
	Let $M$ be a numerical semigroup. The semigroup ring $K[M]$ is a
	complete intersection if and only if $M$ is cyclotomic.
\end{conjecture}

\begin{definition}
	A numerical semigroup $M$ is called \emph{symmetric} if its
	semigroup polynomial $P_M(q)$ is palindromic, that is, if
	$
	P_M(q)=q^{c(M)}P_M(q^{-1}).
	$
\end{definition}

Recall that for every numerical semigroup $M$ we have
\[
K[M]\text{ is a complete intersection}
\quad\Longrightarrow\quad
M\text{ is cyclotomic}
\quad\Longrightarrow\quad
M\text{ is symmetric}.
\]

When $e(M)=3$, Herzog \cite{Herzog1970} gives the reverse
implication from symmetry to complete intersection, so all three
properties are equivalent. For every $e\geq 4$, Sawhney and Stoner \cite{Sawhney2018} constructed a symmetric numerical semigroup
of embedding dimension $e$ that is not cyclotomic.

We prove that \Cref{main-conjecture} holds in embedding dimension four.

\begin{theorem}\label{main-theorem}
	Let $M$ be a cyclotomic numerical semigroup with embedding dimension $e(M)=4$.
	Then $M$ is a complete intersection.
\end{theorem}

\section{Proof of the main theorem}	

\subsection{Bresinsky's Markov basis}

Let $M=\langle n_1,n_2,n_3,n_4\rangle$ be a symmetric numerical
semigroup of embedding dimension four that is not a complete
intersection. Let $R=K[x,y,z,w]$ with the grading given by
\[
\deg x=n_1,\qquad \deg y=n_2,\qquad
\deg z=n_3,\qquad \deg w=n_4.
\]
By \cite{Bresinsky1975}, after renumbering the minimal generators
of $M$, the following five binomials form a Markov basis for $I_M$:
\[
\begin{aligned}
	f_1 &= x^{c_1}-z^{b_3}w^{a_4}, \\
	f_2 &= y^{c_2}-x^{a_1}w^{b_4}, \\
	f_3 &= z^{c_3}-x^{b_1}y^{a_2}, \\
	f_4 &= w^{c_4}-y^{b_2}z^{a_3}, \\
	f_5 &= x^{a_1}z^{a_3}-y^{a_2}w^{a_4}.
\end{aligned}
\]
Here $a_i$ and $b_i$ are positive integers and $c_i=a_i+b_i$
for $1\leq i\leq 4$. For a simpler proof, see \cite{Watanabe2018}.
See also \cite[Theorem~3]{Barucci2014}. For $1\leq i\leq 5$, let $d_i=\deg f_i$.

For $m\in \NN$, we call
\[
Z(m)=\left\{
x^{\alpha_1}y^{\alpha_2}z^{\alpha_3}w^{\alpha_4}
\;\middle|\;
\alpha\in\mathbb{N}^4,\ 
\sum_{i=1}^4 \alpha_i n_i=m
\right\}
\]
the \emph{factorization fiber} of $m$. Note that $Z(m) = \varnothing$ if and only if $m \notin M$. Let $B=\{f_1,\ldots,f_5\}$.
The \emph{fiber graph} on $Z(m)$ has the monomials in $Z(m)$ as
its vertices. Two distinct monomials $S$ and $T$ are adjacent if
there exist a monomial $W$ and a binomial $P-Q\in\pm B$ such that
$S=WP$ and $T=WQ$, where $\pm B=B\cup\{-f:f\in B\}$. Since $B$ generates $I_M$, the Diaconis--Sturmfels theorem
\cite[Theorem~3.1]{Diaconis1998} implies that every nonempty
fiber graph is connected.

\begin{lemma}
	The degrees $d_1,\ldots,d_5$ are pairwise distinct, and for each
	$i$, the fiber $Z(d_i)$ consists of the two relatively prime
	monomials of $f_i$.
\end{lemma}

\begin{proof}
	The ten monomials occurring in $f_1,\ldots,f_5$ are pairwise
	incomparable under divisibility. Indeed, the six mixed monomials
	have distinct two-element supports, and the four pure powers
	involve distinct variables. No pure power divides a mixed monomial,
	since $c_i>a_i$ and $c_i>b_i$ for each $i$. Thus the two monomials of each $f_i$ form a connected component
	of the fiber graph on $Z(d_i)$. Since this graph is connected,
	they form the entire fiber. If $d_i=d_j$ for some $i\ne j$, then $Z(d_i)$ would contain
	the four distinct monomials of $f_i$ and $f_j$, a contradiction.
\end{proof}

\begin{lemma}
	For all distinct $i,j\in\{1,\ldots,5\}$, we have $d_i-d_j\notin M$.
\end{lemma}

\begin{proof}
	Suppose that $d_i-d_j\in M$ for some $i\ne j$. Since $d_i\ne d_j$,
	there is a nonconstant monomial $W$ of degree $d_i-d_j$.
	Multiplying the two monomials of $f_j$ by $W$ gives the two distinct
	monomials in $Z(d_i)$. Both are divisible by $W$, contradicting
	their relative primality.
\end{proof}

Let $d_6$ be the common degree of the four monomials
\[
m_1=x^{c_1}w^{b_4}, \quad
m_2=x^{b_1}y^{c_2}, \quad
m_3=y^{b_2}z^{c_3}, \quad
m_4=z^{b_3}w^{c_4}.
\]
The following diagram shows a cycle in the fiber graph on $Z(d_6)$.
	
\begin{center}
	\begin{tikzpicture}[scale=0.8, transform shape, shorten <=3pt, shorten >=3pt]
		\node (m1) at (0,1.5)  {$x^{c_1}w^{b_4}$};
		\node (m2) at (2.3,0)  {$x^{b_1}y^{c_2}$};
		\node (m3) at (0,-1.5) {$y^{b_2}z^{c_3}$};
		\node (m4) at (-2.3,0) {$z^{b_3}w^{c_4}$};
		
		\draw (m1) -- node[midway, above right] {$f_2$} (m2);
		\draw (m2) -- node[midway, below right] {$f_3$} (m3);
		\draw (m3) -- node[midway, below left]  {$f_4$} (m4);
		\draw (m4) -- node[midway, above left]  {$f_1$} (m1);
	\end{tikzpicture}
\end{center}

\begin{lemma}
	The cycle shown above is the entire fiber graph on $Z(d_6)$.
	
\end{lemma}

\begin{proof}
	 Since $B$ is a Markov basis, the fiber graph on $Z(d_6)$ is
	connected. By inspection, the only terms of the binomials in $B$
	that divide each $m_i$ are those giving the two edges shown at
	$m_i$. Thus no edge leaves the cycle, so it is the entire graph.
\end{proof}

\begin{lemma}
	For $1\leq i\leq 4$, we have $d_i<d_6$, and $Z(d_6-d_i)$
	consists of a single monomial. Moreover, $|d_6-d_5|\notin M$.
\end{lemma}

\begin{proof}
	For $1\leq i\leq 4$, the cycle contains exactly one edge labeled
	by $f_i$. Since these edges are in bijection with the monomials
	in $Z(d_6-d_i)$, this fiber consists of a single monomial. In
	particular, $d_i\leq d_6$. Since $Z(d_i)$ has two elements and
	$Z(d_6)$ has four, we have $d_i<d_6$.
	
	There is no edge labeled by $f_5$, so $d_6-d_5\notin M$.
	If $d_5-d_6$ belonged to $M$, multiplication by a monomial of
	that degree would give an injection $Z(d_6)\longrightarrow Z(d_5)$.
	This is impossible since $Z(d_6)$ has four elements and $Z(d_5)$
	has only two. Hence $|d_6-d_5|\notin M$.
\end{proof}

\begin{remark}
	For example, with the
	generators in the indicated order, we have
	$(d_1,\ldots,d_6)=(15,12,16,14,13,22)$ for $M=\langle 5,6,8,7\rangle$
	and $(d_1,\ldots,d_6)=(80,87,78,81,112,107)$ for
	$M=\langle 20,29,26,27\rangle$. The degree $d_5$ can also be
	smaller than all four of $d_1,\ldots,d_4$. For instance, for
	$M=\langle 7,6,10,11\rangle$ we have
	$(d_1,\ldots,d_6)=(21,18,20,22,17,32)$. 
\end{remark}

\begin{corollary}\label{characterisation-E}
	The six degrees $d_1,\ldots,d_6$ are pairwise distinct, and every
	positive difference between two elements of $E=\{d_1,\ldots,d_6\}$
	has at most one factorization.
\end{corollary}

\begin{proof}
	By the preceding lemmas, the four differences $d_6-d_i$ for
	$1\leq i\leq 4$ are positive and each has a unique factorization.
	For every other pair of indices, the absolute difference lies
	outside $M$, so it has no factorization and is nonzero since
	$0\in M$.
\end{proof}


\subsection{Free resolution}

\begin{theorem}[Barucci--Fröberg--Şahin]
	The minimal graded free $R$-resolution of the semigroup ring $K[M]\cong R/I_M$ is
	\[
	0 \longleftarrow K[M]
	\longleftarrow R
	\xleftarrow{(f_1,\ldots,f_5)} F_1
	\xleftarrow{\hspace{1em}A\hspace{1em}} F_2
	\xleftarrow{(f_1,\ldots,f_5)^{\mathsf T}} R(-D)
	\longleftarrow 0,
	\]
	where $D$ is the degree of the generator of the last free module,
	\[
	F_1=\bigoplus_{i=1}^5 R(-d_i),
	\qquad
	F_2=\bigoplus_{i=1}^5 R(-(D-d_i)),
	\]
	and $A$ is the alternating matrix
	\[
	A=
	\begin{pmatrix}
		0        & z^{a_3}  & 0        & y^{a_2}  & w^{b_4} \\
		-z^{a_3} & 0        & -w^{a_4} & 0        & x^{b_1} \\
		0        & w^{a_4}  & 0        & x^{a_1}  & y^{b_2} \\
		-y^{a_2} & 0        & -x^{a_1} & 0        & z^{b_3} \\
		-w^{b_4} & -x^{b_1} & -y^{b_2} & -z^{b_3} & 0
	\end{pmatrix}
	\]
\end{theorem}

\begin{proof}
	Up to a choice of signs, the differentials are given in \cite[Theorem~4]{Barucci2014}.
	Since they are homogeneous of degree zero, the entries $f_i$
	of the first and last differentials give the shifts $d_i$ in
	$F_1$ and $D-d_i$ in $F_2$, respectively.
\end{proof}

The resolution gives the Hilbert series
\[
H_M(q)=\frac{Q_M(q)}{\prod_{j=1}^4(1-q^{n_j})},
\]
where
\begin{equation}\label{hilbert-denominator}
	Q_M(q)=1-\sum_{i=1}^5 q^{d_i}
	+\sum_{i=1}^5 q^{D-d_i}-q^D.
\end{equation}

\begin{lemma}
	We have
	\[
	D=\deg Q_M=F(M)+\sum_{j=1}^4 n_j.
	\]
\end{lemma}

\begin{proof}
	Since the shifts $d_i$ and $D-d_i$ are positive for every $i$,
	the leading term of $Q_M(q)$ in \eqref{hilbert-denominator} is
	$-q^D$. Hence $\deg Q_M=D$.
	
	Comparing degrees in
	\begin{equation}\label{hilbert-series}
		(1-q)Q_M(q)=P_M(q)\prod_{j=1}^4(1-q^{n_j})
	\end{equation}
	and using $\deg P_M=F(M)+1$, we obtain the second equality.
\end{proof}

\begin{remark}
	The equality $D=F(M)+\sum_{j=1}^4 n_j$ also follows from
	\cite[Proposition~9]{Barucci2014}, since $M$ is symmetric
	and hence $F(M)$ is its unique pseudo-Frobenius number.
\end{remark}


\begin{lemma}\label{2D-formular}
	We have
	\[
	2D=d_1+d_2+d_3+d_4+d_5.
	\]
\end{lemma}

\begin{proof}
	Since $1-q$ divides each factor $1-q^{n_j}$, it follows from
	\eqref{hilbert-series} that $(1-q)^3$ divides $Q_M(q)$.
	In particular, $Q_M'(1)=0$. Differentiating the expression for
	$Q_M(q)$ in \eqref{hilbert-denominator} and evaluating at $q=1$ gives
	\[
	0=-\sum_{i=1}^5 d_i+\sum_{i=1}^5(D-d_i)-D
	=4D-2\sum_{i=1}^5 d_i. \qedhere
	\]
\end{proof}

\begin{lemma}
	We have
	\[
	d_1+d_2+d_3+d_4=d_5+2d_6.
	\]
	In particular, $D=d_5+d_6$.
\end{lemma}

\begin{proof}
	Since $c_2=a_2+b_2$ and $c_4=a_4+b_4$, we have
	\[
	x^{c_1}y^{c_2}z^{c_3}w^{c_4}
	=(y^{a_2}w^{a_4})(x^{c_1}w^{b_4})(y^{b_2}z^{c_3}).
	\]
	The monomial on the left has degree $d_1+d_2+d_3+d_4$.
	On the right, the first factor is a term of $f_5$ and thus has
	degree $d_5$. The other two factors are $m_1$ and $m_3$, both of
	degree $d_6$. Comparing degrees gives the first identity.
	
	Adding $d_5$ to both sides and using \Cref{2D-formular}, we obtain $D=d_5+d_6$.
\end{proof}	

\begin{proof}[Second Proof]
	The $(1,5)$-entry of $A$ gives a map
	\[
	R(-(D-d_5)) \xrightarrow{\;w^{b_4}\;} R(-d_1).
	\]
	Since this map has degree zero, we have
	\[
	D-d_5=d_1+b_4n_4=\deg(x^{c_1}w^{b_4})=d_6.
	\]
	Thus $D=d_5+d_6$. By \Cref{2D-formular}, we obtain
	\[
	d_1+d_2+d_3+d_4=2D-d_5=d_5+2d_6. \qedhere
	\]
\end{proof}

\begin{lemma}\label{D2-inequality-1}
	The degrees $d_1,\ldots,d_6$ satisfy the strict inequality
	\[
	\sum_{i=1}^6 d_i^2>D^2.
	\]
\end{lemma}

\begin{proof}
	Using $D=d_5+d_6$ and $d_5=\bigl(\sum_{i=1}^4 d_i\bigr)-2d_6$,
	we obtain
	\begin{align*}
		\sum_{i=1}^6 d_i^2-D^2
		&=\sum_{i=1}^4 d_i^2-2d_5d_6 \\
		&=\sum_{i=1}^4 \bigl(d_i^2-2d_i d_6+d_6^2\bigr) \\
		&=\sum_{i=1}^4 (d_i-d_6)^2.
	\end{align*}
	The last sum is positive since $d_1<d_6$.
\end{proof}

\subsection{Squarefree divisor complexes}

The term \emph{squarefree divisor complex} was introduced in
\cite{Bruns1997}, where these complexes were used to compute the
multigraded Betti numbers of semigroup rings via simplicial homology.
See \cite{Autry2021} for further references. Here we use these complexes
to compute the coefficients of the Hilbert numerator $Q_M(q)$.

\begin{definition}
	For $m\in\NN$, the \emph{squarefree divisor complex} of $m$ is
	the simplicial complex
	\[
	\Delta_m
	=\left\{F\subset [4] : m-\sum_{i\in F}n_i\in M\right\},
	\]
	where $[4]=\{1,2,3,4\}$.
\end{definition}

For a monomial $T=x^{u_1}y^{u_2}z^{u_3}w^{u_4}$, write
$\supp(T)=\{i\in[4] : u_i>0\}$. Then $\Delta_m$ is generated by
the supports of the monomials in $Z(m)$, that is,
\[
\Delta_m=\langle \supp(T) : T\in Z(m)\rangle.
\]
Note that $\Delta_m=\varnothing$ if and only if $m\notin M$.
For $m=0$, we have $Z(0)=\{1\}$ and $\supp(1)=\varnothing$,
so $\Delta_0=\{\varnothing\}$ consists only of the empty face.

\begin{proposition} 
	For every $m\in\NN$, we have
	\[
	[q^m]Q_M(q)=\sum_{F\in\Delta_m}(-1)^{|F|}.
	\]
\end{proposition}

\begin{proof}
	See \cite[Section~1]{Autry2021}.
\end{proof}

Now consider the set
\[
U=\{m\in M : |Z(m)|\geq 2\}
\]
of elements of $M$ with at least two factorizations. The set $U$ is
an ideal of $M$, that is, $M+U\subset U$. Indeed, for $m\in M$ and
$u\in U$, multiplication by any monomial in $Z(m)$ gives an injection
$Z(u)\longrightarrow Z(m+u)$.

\begin{lemma}
	The polynomial $Q_M(q)-1$ is supported on $U$.
\end{lemma}

\begin{proof}
	Since $Q_M(0)=1$, it suffices to consider $m>0$ with $m\notin U$.
	If $m\notin M$, then $\Delta_m=\varnothing$, so $[q^m]Q_M(q)=0$. If $m\in M$, then $Z(m)$ consists of a single monomial $T$.
	Thus $\Delta_m$ is the simplex on $S=\supp(T)$. Since $m>0$,
	the set $S$ is nonempty, and hence
	\[
	[q^m]Q_M(q)=\sum_{F\subset S}(-1)^{|F|}
	=(1-1)^{|S|}=0. \qedhere
	\]
\end{proof}

\subsection{Formal logarithm}

In \cite{Zhang2026}, the formal logarithm was used to study the
cyclotomicity of a family of symmetric numerical semigroups.
Here we use the formal logarithm of $Q_M$ to compute power sums
of the reciprocals of its roots. When the roots lie on the unit
circle, these power sums can be interpreted as inner products.

Let $Q_M(q)$ be the Hilbert numerator. Since $Q_M(0)=1$, its
\emph{formal logarithm} is defined in the ring of formal power series $\CC[[q]]$ by
\[
\log Q_M(q)
=\sum_{n\geq 1}(-1)^{n+1}\frac{(Q_M(q)-1)^n}{n}.
\]

Let $\alpha_1,\ldots,\alpha_D\in\CC$ be the roots of $Q_M(q)$, counted
with multiplicity. Since $Q_M(0)=1$, we have
\[
Q_M(q)=\prod_{i=1}^D \left(1-\frac{q}{\alpha_i}\right).
\]
For $n\in\mathbb{Z}$, let
\[
s_n=\sum_{i=1}^D \alpha_i^{-n}.
\]
Taking the formal logarithm gives
\[
\log Q_M(q)=-\sum_{n\geq 1}\frac{s_n}{n}\,q^n.
\]
Thus $s_n=-n[q^n]\log Q_M(q)$ for $n\geq 1$, where $[q^n]$ denotes
the coefficient of $q^n$.

\begin{lemma}\label{log-agrees-with-Q}
	The series $\log Q_M(q)$ is supported on $U$ and agrees with
	$Q_M(q)-1$ in every degree outside $U+U$. In particular, for $n>0$,
	we have $s_n=-n[q^n]Q_M(q)$ if $n\notin U+U$, and $s_n=0$
	if $n\notin U$.
\end{lemma}

\begin{proof}
	Write $A=Q_M(q)-1$. Since $A$ is supported on $U$ and
	$U+U\subset U$, each power $A^k$ with $k\geq 2$ is supported
	on $kU\subset U+U$. Hence
	\[
	\log Q_M(q)-A=\sum_{k\geq 2}\frac{(-1)^{k+1}}{k}A^k
	\]
	is supported on $U+U\subset U$. The assertions about $s_n$
	follow from $s_n=-n[q^n]\log Q_M(q)$.
\end{proof}

\begin{proposition}
	We have
	\[
	U=\bigcup_{i=1}^5(d_i+M).
	\]
\end{proposition}

\begin{proof}
	Each $d_i$ belongs to $U$, since the two monomials of $f_i$
	have degree $d_i$. As $U$ is an ideal of $M$, we have
	$d_i+M\subset U$ for every $i$.
	
	Conversely, let $m\in U$. The fiber graph on $Z(m)$ is connected
	and has at least two vertices, so it contains an edge. Its endpoints
	are $WP$ and $WQ$ for some monomial $W$ and some $f_i=P-Q$.
	Hence $m=\deg W+d_i\in d_i+M$.
\end{proof}

\begin{corollary}
	We have
	\[
	U+U=\bigcup_{i=1}^5(d_i+U).
	\]
\end{corollary}

\begin{proof}
	Since $U$ is an ideal of $M$ and $0\in M$, we have $M+U=U$.
	By the preceding proposition,
	\[
	U+U=\bigcup_{i=1}^5(d_i+M+U)
	=\bigcup_{i=1}^5(d_i+U). \qedhere
	\]
\end{proof}

\begin{lemma}
	No element of $E$ lies in $U+U$.
\end{lemma}

\begin{proof}
	Suppose that $e\in E\cap(U+U)$. By the preceding corollary,
	$e-d_j\in U$ for some $1\leq j\leq 5$. Since $0\notin U$,
	this is a positive difference of two elements of $E$.
	By \Cref{characterisation-E}, it has at most one factorization,
	whereas every element of $U$ has at least two.
\end{proof}

\begin{lemma} \label{orthogonality}
	We have $s_{d_i}=d_i$ for $1\leq i\leq 5$ and $s_{d_6}=-d_6$.
	Moreover, for all distinct $i,j\in\{1,\ldots,6\}$, we have
	$
	s_{|d_i-d_j|}=0.
	$
\end{lemma}

\begin{proof}
	Since no element of $E$ lies in $U+U$, \Cref{log-agrees-with-Q}
	gives $s_{d_i}=-d_i[q^{d_i}]Q_M(q)$ for $1\leq i\leq 6$.
	
	For $1\leq i\leq 5$, the fiber $Z(d_i)$ consists of the two
	relatively prime monomials of $f_i$. Their supports are disjoint,
	so $\Delta_{d_i}$ consists of two simplices on disjoint nonempty
	vertex sets. Each simplex has alternating face sum zero, and their
	only common face is the empty face. Hence $[q^{d_i}]Q_M(q)=-1$,
	which gives $s_{d_i}=d_i$.
	
	The supports of the four monomials in $Z(d_6)$ are
	$\{1,4\}$, $\{1,2\}$, $\{2,3\}$, and $\{3,4\}$.
	Thus $\Delta_{d_6}$ is a cycle with four vertices and four edges,
	so $[q^{d_6}]Q_M(q)=1-4+4=1$. Hence $s_{d_6}=-d_6$.
	
	Finally, for $i\ne j$, the difference $|d_i-d_j|$ is positive
	and has at most one factorization by \Cref{characterisation-E}.
	It therefore lies outside $U$, so \Cref{log-agrees-with-Q} gives
	$s_{|d_i-d_j|}=0$.
\end{proof}

\subsection{Using cyclotomicity}

Suppose, for a contradiction, that $M$ is cyclotomic. Then $P_M(q)$
is a product of cyclotomic polynomials. By \eqref{hilbert-series} and
unique factorization in $\mathbb{Q}[q]$, so is $-Q_M(q)$. In particular,
$\alpha_1,\ldots,\alpha_D$ are roots of unity.

For each $n \in \NN $, define
\[
v_n=(\alpha_1^{-n},\ldots,\alpha_D^{-n})\in\CC^D.
\]
We equip $\CC^D$ with the standard Hermitian inner product
\[
\langle u,v\rangle=\sum_{i=1}^D \overline{u_i}\,v_i.
\]
The following proposition relates the inner products of these vectors
to the power sums $s_n$.

\begin{proposition} \label{scalarproduct}
	For integers $0\leq a\leq b$, we have
	\[
	\langle v_a,v_b\rangle=s_{b-a},
	\]
	where $s_0=D$.
\end{proposition}

\begin{proof}
	Since each $\alpha_i$ is a root of unity, we have
	$\overline{\alpha_i^{-a}}=\alpha_i^a$. Hence
	\[
	\langle v_a,v_b\rangle
	=\sum_{i=1}^D \overline{\alpha_i^{-a}}\,\alpha_i^{-b}
	=\sum_{i=1}^D \alpha_i^{-(b-a)}
	=s_{b-a}. \qedhere
	\]
\end{proof}

%

\begin{lemma}[Bessel's inequality]
	Let $v_1,\ldots,v_n\in\CC^D$ be pairwise orthogonal nonzero
	vectors. Then, for every $w\in\CC^D$, we have
	\[
	\sum_{i=1}^n
	\frac{|\langle w,v_i\rangle|^2}{\|v_i\|^2}
	\leq \|w\|^2.
	\]
\end{lemma}

\begin{proof}
	Apply \cite[Theorem~6.26]{Axler2024} to the orthonormal vectors \(v_i/\|v_i\|\).
\end{proof}

\begin{lemma}\label{D2-inequality-2}
	The degrees $d_1,\ldots,d_6$ satisfy
	\[
	\sum_{i=1}^6 d_i^2\leq D^2.
	\]
\end{lemma}

\begin{proof}
	Since $|\alpha_j|=1$ for every $j$, we have $\|v_n\|^2=D$
	for every $n\in\NN$. By \Cref{orthogonality} and \Cref{scalarproduct}, the vectors
	$v_{d_1},\ldots,v_{d_6}$ are pairwise orthogonal. Applying
	Bessel's inequality to $v_0$ gives
	\[
	\frac{1}{D}\sum_{i=1}^6 d_i^2
	=\sum_{i=1}^6
	\frac{|\langle v_0,v_{d_i}\rangle|^2}{\|v_{d_i}\|^2}
	\leq \|v_0\|^2=D,
	\]
	since $|\langle v_0,v_{d_i}\rangle|=|s_{d_i}|=d_i$.
\end{proof}

\begin{proof}[Proof of \Cref{main-theorem}]
	Let $M$ be a cyclotomic numerical semigroup of embedding dimension
	four. Then $M$ is symmetric and all roots of its Hilbert numerator
	$Q_M$ lie on the unit circle. If $M$ were not a complete
	intersection, \Cref{D2-inequality-1,D2-inequality-2} would give
	\[
	D^2<\sum_{i=1}^6 d_i^2\leq D^2.
	\]
	This contradiction shows that $M$ is a complete intersection.
\end{proof}

\section*{AI declaration}

I used ChatGPT (OpenAI, model GPT-6.2 Astra) to help develop the proof
of the main theorem, in particular the argument involving the formal
logarithm of the Hilbert numerator and the power sums of its inverse
roots. I also used it to translate parts of the manuscript from German
into English and to revise the exposition.

While preparing this manuscript for submission, we became aware of
the preprint by Xing~\cite{Xing2026}, which proves the same result.
The proof presented here was obtained independently.

Lean code accompanying this paper is available in the repository
\cite{Niederdrenk2026Lean}.

\printbibliography
	
\end{document}